\documentclass[11pt,a4paper]{article}
\usepackage[margin=26mm,top=27mm,bottom=27mm,headheight=14pt]{geometry}
\usepackage[T1]{fontenc}
\usepackage{lmodern,amsmath,amssymb,amsthm,microtype}
\usepackage{xcolor}
\usepackage[hidelinks,hyperfootnotes=false,pdfauthor={Xiaoyu Liu},
  pdftitle={An exact bound for partitions into odd induced subgraphs}]{hyperref}
\newtheorem{theorem}{Theorem}[section]
\newtheorem{lemma}[theorem]{Lemma}
\newcommand{\F}{\mathbb F_2}
\makeatletter
\AddToHookNext{cmd/@makecol/before}{\raggedbottom}
\makeatother
\newtheorem{corollary}[theorem]{Corollary}
\newcommand{\mono}{d_{\mathrm{same}}}

\author{Xiaoyu Liu\thanks{Corresponding author. School of Mathematics and Statistics, Fuzhou University, Fuzhou 350108, China. Email: \texttt{2143084225@qq.com}.}}
\makeatletter
\renewcommand{\maketitle}{%
  \thispagestyle{plain}
  \begingroup
  \renewcommand{\thefootnote}{\fnsymbol{footnote}}%
  \vspace*{-8pt}
  {\centering
  \LARGE\bfseries An exact bound for partitions\\[0pt]
  into odd induced subgraphs\par
  \vspace{15pt}
  \normalfont\large\@author\par}
  \@thanks
  \endgroup
  \setcounter{footnote}{0}
  \vspace{32pt}
}
\makeatother
\begin{document}
\maketitle
\begin{abstract}
We determine the maximum number of odd induced subgraphs needed to
partition a graph of order $n$ whose components all have even order.
For all sufficiently large even $n$ the answer is
$\lfloor(1+\sqrt{8n-15})/2\rfloor$, settling a conjecture of Scott.
The proof allows prescribed degree parities and characterises all
smallest obstructions to a partition into at most $k$ classes for large $k$.
\end{abstract}\vspace{4pt}
{\small
\par
\vspace{5pt}
\par
}

\section{Introduction}

A graph is \emph{odd} if all its degrees are odd. An \emph{odd colouring}
of a finite simple graph $G$ is a partition of its vertex set into
classes inducing odd graphs. Each class meets each component of $G$
in an even number of vertices, by the handshaking lemma.
Scott~\cite{Scott} proved that an odd colouring exists whenever every
component has even order. Belmonte and Sau~\cite{BS} studied the
complexity of finding odd colourings.

For even $n$, let $p(n)$ be the maximum, over all such graphs of order
$n$, of the least number of colours in an odd colouring.
Scott~\cite{Scott} obtained $p(n)=O(n/\sqrt{\log\log n})$ and conjectured
that $p(n)\sim c\sqrt n$ for some constant $c$.
Aashtab et al.~\cite{AAGS} showed that four colours suffice for
connected subcubic graphs of even order. Belmonte et al.~\cite{BHKM}
proved a square-root bound for graphs of girth at least seven.
In this paper, we settle Scott's conjecture by determining the exact
value of $p(n)$ for all sufficiently large even $n$.

\begin{theorem}\label{sharp}
For all sufficiently large even $n$,
\[
 p(n)=\left\lfloor\frac{1+\sqrt{8n-15}}{2}\right\rfloor .
\]
In particular, $p(n)=\sqrt{2n}+O(1)$. A connected bipartite graph
attains the maximum.
\end{theorem}

For the lower bound, write $T_k=\binom{k+1}{2}$.
The integer in Theorem~\ref{sharp} is
$k+1$ exactly when $T_k+2\le n\le T_{k+1}+1$.
Start with Scott's example, the graph obtained by subdividing each
edge of $K_k$ once. It has $T_k$ vertices. Each subdivision vertex
needs exactly one neighbour of its own colour, so the $k$ original
vertices have distinct colours.

Add a vertex $z$ adjacent to all original vertices and attach a leaf to
$z$. The leaf must have the colour of $z$. If $z$ shared its colour with
an original vertex, its same-colour degree would be two. Thus a new
colour is needed. Attaching $n-T_k-2$ further leaves to one original
vertex preserves this argument and gives a connected bipartite graph
of the required even order.

For the upper bound, we generalise the problem.
When a graph is split at a vertex, its two sides may contribute
different parities at that vertex. We therefore allow a label
$\ell(v)\in\F$ at each vertex. Write $\ell(X)=\sum_{v\in X}\ell(v)$
and $d_X(v)=|N(v)\cap X|$. We take all parity sums in $\F$.

A set $X$ is \emph{admissible} if $d_X(v)\equiv\ell(v)\pmod 2$ for
every $v\in X$. A colouring is admissible if every class is admissible.
We call a labelling \emph{feasible} if its sum on each component is zero.
This is necessary by handshaking and sufficient by the forest argument
in the proof of Corollary~\ref{coarse} (see also Gutin and Yeo~\cite{GY}).

Let $m(k)$ be the least order of a graph with a feasible labelling
for which $k$ colours do not suffice. Throughout, a colouring with
$k$ colours may leave some colours unused.

\begin{theorem}\label{threshold}
For all sufficiently large $k$, $m(k)=T_k+1$. The minimisers are
precisely the following labelled graphs. Start with $k$ vertices and
arbitrary edges among them. For each pair add a vertex labelled $1$
whose neighbourhood is that pair. Add one vertex labelled $0$
adjacent precisely to the original $k$ vertices. The original labels
are arbitrary subject to feasibility.
\end{theorem}

The construction gives $m(k)\le T_k+1$ for every $k\ge2$. The pairs
force the original vertices to have distinct colours, and the vertex
labelled $0$ cannot use any of these colours.

For $T_k+2\le n\le T_{k+1}+1$, Theorem~\ref{threshold} at $k+1$ gives
the upper bound in Theorem~\ref{sharp}. Indeed, a counterexample with
all labels $1$ would have to attain $m(k+1)=T_{k+1}+1$, yet every
minimiser has a vertex labelled $0$.

It suffices to prove Theorem~\ref{threshold} for all sufficiently large
$k$ satisfying
\begin{equation}\label{gap}
 m(k)-m(k-1)\le k .
\end{equation}
Indeed, the nonnegative integers $e_k=T_k+1-m(k)$ satisfy
$e_k\ge e_{k-1}$ exactly when~\eqref{gap} holds. Once the theorem is
proved at those indices, every positive $e_k$ for large $k$ must be
strictly smaller than $e_{k-1}$. Hence the sequence reaches zero and
stays there. At every subsequent index~\eqref{gap} holds, giving the
classification as well.

We briefly outline the proof of Theorem~\ref{threshold}.
The pairs forced apart by degree-two vertices in a minimum obstruction
form disjoint cliques. If the largest has order $a$, we construct a
colouring with $a+o(k)$ colours, so $a=k-o(k)$. If $a<k$, we can
delete one clique vertex, its witnesses and enough other vertices to
save a colour by~\eqref{gap}.
This forces $a=k$ and leaves just one vertex to account for.

\section{Deleting and restoring vertices}\label{sec:tools}

For graphs of order $n$ without isolated vertices, Ferber and
Krivelevich~\cite{FK} proved a linear lower bound on the order of a
largest odd induced subgraph. Ai et al.~\cite{Ai} proved an analogous bound
for arbitrary prescribed parities. Gutin, Hao and Zhou~\cite{GHZ} obtained a bound of $2n/21$,
which Guo et al.~\cite{Guo} improved to $n/5$.
We derive the weaker bound needed here using their completion
argument, Zeng's odd-cut method~\cite{Zeng} and Gallai's even
partition theorem (see Lov\'asz~\cite{LovaszBook}).

\begin{lemma}\label{one}
For any labelling, if $G[X]$ has no isolated vertices, then $X$
contains an admissible set of size at least $|X|/8$.
\end{lemma}
\begin{proof}
Put each vertex of $X$ in $P$ independently with probability $1/2$.
Let $Q$ consist of the vertices $v\in X\setminus P$ with
$d_P(v)\equiv\ell(v)$. Conditional on $v\notin P$, exposing a neighbour
of $v$ last makes either parity equally likely. Thus we can fix a choice
with $|Q|\ge |X|/4$.

Keeping $Q$ fixed, shrink $P$ to an inclusion-minimal subset preserving
these parities on $Q$. The $Q\times P$ adjacency matrix has independent
columns over $\F$, since any nonempty collection summing to zero
could be removed. Its rows therefore span $\mathbb{F}_2^{P}$. Keep all rows outside
a row basis, then add a subset of the basis to make the total row sum
$(\ell(v))_{v\in P}$. The retained rows form a set $Q'$ of size at least
$|Q|-|P|$. The cut $(P,Q')$ now has the prescribed crossing parities on
both sides.

By Gallai's theorem $G[P\cup Q']$ splits into two even induced graphs.
Indeed, its Laplacian $L$ over $\F$ satisfies
$w^{\mathsf T}\operatorname{diag}L=w^{\mathsf T}Lw$ for every $w$.
Hence $\operatorname{diag}L\in(\ker L)^\perp=\operatorname{im}L$.
For a solution of $Lz=\operatorname{diag}L$, the cut given by $z$
has crossing parities $Lz$, hence even internal degrees.

Add the two binary cut indicators at each vertex. An edge has equal
new colours at its ends precisely when it crosses both cuts or neither.
Thus the new internal degree modulo two is the crossing degree of the
first cut plus the internal degree of the second. Both classes are
admissible and the larger has size at least $|Q|/2$.
\end{proof}

In a connected labelled graph of order $N$, let $s$ be the largest
size of an admissible set, possibly empty, whose deletion leaves a
nonempty connected graph. We may designate a vertex $r$ that must
survive. The labelling need not be feasible.
Write $N(X)=\bigcup_{x\in X}N(x)$.

We use a simple sampling bound twice. To meet $m$ sets of size at
least $d>0$ on $u$ points, take $\lceil(u/d)\log(2m)\rceil$ independent
uniform draws. Each set is missed with probability at most $1/(2m)$,
so with positive probability none is missed.

\begin{lemma}\label{delete}
With or without a designated vertex, the following hold.
\begin{enumerate}
\item[(i)] Partition the vertices other than $r$, if present, into
$H,L$. Suppose every vertex of $H$ has degree at least $D\ge1$ and
$L$ is independent with all degrees at least two. There is a set
$C$ of size $O(s+(N/D)\log(2N))$ such that $N(H\setminus C)\subseteq C$.
\item[(ii)] Suppose $G-v$ is connected and $X\subseteq N(v)$ is
independent with every vertex of degree at least two. If $\{v\}\cup X$
avoids the designated vertex, then
$|X|\le8s+|N(X)|$.
\end{enumerate}
\end{lemma}
\begin{proof}
(i) Assume $H\ne\varnothing$. By the sampling bound, we can meet the
neighbourhoods of $H$ by $O((N/D)\log(2N))$ vertices. Include $r$ if present. Every vertex is within distance two of this
set, since $L$ is independent. Map each vertex to a nearest selected
vertex. Adjacent vertices have images at distance at most five, so
joining selected vertices at distance at most five gives a connected
graph. Adding paths for its spanning tree gives a connected set $B$
of size $O((N/D)\log(2N))$.

Let $M$ consist of the vertices of $H\setminus B$ with a neighbour in
$L\setminus B$ and put $U=H\setminus(B\cup M)$. Each vertex of
$L\setminus B$ with no neighbour in $B$ specifies one pair of its
neighbours in $M$. Take a maximal independent set $I$ in the graph
of these pairs on $M$.

We may delete any subset of $I\cup U\cup(L\setminus B)$ and retain
connectivity. Indeed, every surviving vertex of $H\setminus B$ has
a neighbour in $B$. Each surviving vertex of $L\setminus B$ either
meets $B$ or has a specified pair with at least one end outside $I$.

The union of $I$ and its neighbours in $L\setminus B$ has no isolates
and size at least $|M|$. Indeed, each vertex in $M\setminus I$ is
paired to one in $I$ by maximality, with distinct vertices specifying
these pairs. Lemma~\ref{one} gives $|M|\le8s$ and likewise at most
$8s$ nonisolated vertices in $G[U]$. Add these vertices and $M$ to
$B$ to form $C$. Each vertex of $H\setminus C$ is isolated in $G[U]$
and misses $L\setminus B$, so all its neighbours lie in $C$.

\smallskip\noindent
(ii) Assume $X\ne\varnothing$. Each $x\in X$ has a neighbour in
$G-v-X$ by independence and the degree assumption. Each component
of $G-v-X$ meets $N(X)\setminus\{v\}$ since $G-v$ is connected.
Thus the number $c$ of components satisfies $1\le c\le |N(X)|-1$.

Restore at most $c-1$ vertices of $X$ to connect these components.
As long as the graph is disconnected, some omitted vertex meets two
current components, since $G-v$ is connected and $X$ is independent.
Restore one more vertex if needed to keep a neighbour of $v$. Write
$X'$ for the vertices still omitted. Both $v$ and every vertex in $X'$
touch the retained connected graph, so any subset of $\{v\}\cup X'$
can be deleted. If $X'\ne\varnothing$, apply Lemma~\ref{one} to the
star on this set to get $|X'|\le8s$. Thus $|X|\le c+8s$.
\end{proof}

A vertex of degree two labelled $1$ forces its neighbours to differ in
colour and can then contribute to either neighbour alone. We generalise
this second property.

\begin{lemma}\label{parity}
Let $A$ be coloured and let $Y$ be a disjoint independent set of
vertices labelled $1$ with all neighbours in $A$. Suppose that
\begin{enumerate}
\item[(a)] each $y\in Y$ sees some colour an odd number of times, and
\item[(b)] there is a tree on $A$ whose edges $uv$ have distinct
\emph{witnesses} $y\in Y$ adjacent to $u,v$ such that the colour of
each occurs just once in $N(y)$.
\end{enumerate}
Then $Y$ can be coloured to satisfy its own labels and contribute
any prescribed parities to the same-colour degrees on $A$ whose sum
is $|Y|$ modulo two.
\end{lemma}
\begin{proof}
Give each nonwitness a colour of odd multiplicity in its neighbourhood
and subtract its contributions from the demands. Each tree witness
can contribute one to either endpoint alone. Root the tree and work
from the leaves up. At each nonroot vertex use the witness of its
parent edge to satisfy its outstanding demand. The root equation then
holds because every vertex of $Y$ contributes an odd total.
\end{proof}

For later use, if $G-Y$ is coloured, let $\mono(v)$ count neighbours
of $v$ of its own colour there. The remaining demand at $v\in A$ is
$\ell(v)-\mono(v)$ modulo two. If the labelling is feasible and every
vertex outside $A\cup Y$ is already correct, the sum condition follows
automatically. Each same-colour edge of $G-Y$ counts twice, so the
sum of the demands on $A$ equals $\ell(V(G)\setminus Y)\equiv |Y|$.

Call $(G,\ell)$ \emph{$k$-critical} if $\ell$ is feasible, $k$ colours
do not suffice, and every proper induced subgraph admits $k$ colours
under every feasible labelling. Such a graph is 2-connected for
$k\ge2$. Indeed, components can reuse colours. At a cutvertex $v$,
colour each component $Q$ of $G-v$ together with $v$, giving $v$ the
temporary label $\ell(V(Q))$. Permute the colours to agree at $v$.
The contributions at $v$ sum to $\ell(v)$, a contradiction.

We adapt the adjacent-vertex reduction of Belmonte et al.~\cite{BHKM}.
We will use it first on $G$, then after setting aside a set $A$
whose vertices are forced to have distinct colours.

\begin{lemma}\label{low}
Let $(G,\ell)$ be $k$-critical, $k\ge4$. Take $A=Y=\varnothing$,
or disjoint sets $A,Y$ with $2\le |A|<k$ such that all members of
$Y$ have label $1$ and their neighbourhoods are exactly the pairs
in $A$, each represented at least once. Put $R=V(G)\setminus(A\cup Y)$.
Then, for every $x\in R$,
\[
 d_R(x)\ge
 \begin{cases}
 d_A(x) & \text{if }\ell(x)=1,\\
 k-d_A(x) & \text{if }\ell(x)=0.
 \end{cases}
\]
Moreover, the vertices $x\in R$ with $d_R(x)<k/4$ form an independent set.
\end{lemma}
\begin{proof}
Use a palette of $k$ colours containing $A$ as colour names.
The witnesses in $Y$ force distinct colours on $A$, so we may name
the colour of each $i\in A$ by $i$. The parity required within $R$ at a vertex $x\in R$ of colour $i$
is then $\ell_i(x)=\ell(x)+\mathbf1_{\{i\in N(x)\cap A\}}$.
Once these requirements hold on $R$, applying Lemma~\ref{parity} with $Y$ finishes
the colouring if $A\ne\varnothing$. In particular, when colouring a
smaller induced graph retaining $A\cup Y$, we may adjust one label on
$A$ to make its component feasible. We will discard the colours on
$Y$ and correct $A$ for its original labels at the end.

Let $Z_x=\{i:\ell_i(x)=0\}$. If $|Z_x|>d_R(x)$, colour the connected
graph $G-x$ and give $x$ a colour in $Z_x$ absent from its neighbours
in $R$. When $A$ is empty the inequality implies $\ell(x)=0$, so the
deletion is feasible in this case too. This contradicts criticality.
Thus $|Z_x|\le d_R(x)$, giving the two bounds.

Suppose now that $x,y\in R$ are adjacent and $d_R(x),d_R(y)<k/4$.
Consider the components of $G-\{x,y\}$ disjoint from $A$.

\smallskip\noindent
\emph{Case 1.} Each such component has even label sum.
Colour the remainder, adjusting a label on $A$ if necessary. Give
$x,y$ a common colour outside $Z_x\cup Z_y$ avoiding their other
neighbours in $R$. At most $2(d_R(x)+d_R(y))<k$ colours are excluded.
Each of $x,y$ now has exactly one same-colour neighbour in $R$.

\smallskip\noindent
\emph{Case 2.} Some such component $Q$ has odd label sum.
Then $V(Q)\subseteq R$ since all vertices in $Y$ still meet $A$.
By 2-connectivity, $Q$ attaches to both $x$ and $y$.

Colour $G-V(Q)-x$. It is connected since $Q$ attaches only through
$y$ in $G-x$. If $A$ is empty, the bounds above give $\ell(x)=1$,
so the remaining sum is even. Choose $i\notin Z_x$ absent from the
neighbours of $x$ in $R\setminus V(Q)$, including $y$. At most
$|Z_x|+d_R(x)<k/2$ colours are excluded.

Separately colour $G[V(Q)\cup\{x\}]$ with $x$ labelled $1$.
This labelling is feasible. Permute its colours to give $x$ colour $i$
and to avoid the colour of $y$ on $N(y)\cap V(Q)$. Indeed, fewer than
$k/4$ colours occur there, so we may map an absent colour other than
that of $x$ to the colour of $y$. No edge from $Q$ to $y$ is now
monochromatic, and $x$ has the required parity $\ell_i(x)=1$ within
$R$. All other vertices of $R$ retain their required parities.
Thus either case contradicts criticality.
\end{proof}

\begin{corollary}\label{coarse}
Every feasibly labelled graph of order $N$ admits an admissible
colouring with $O(\sqrt N\log(2N))$ colours.
\end{corollary}
\begin{proof}
First, a colouring always exists. Pair the vertices labelled $1$
within each component and take the symmetric difference of paths
joining the paired vertices. This gives a spanning subgraph with the
prescribed degree parities. Among all such subgraphs take one with
the fewest edges. It is a forest of induced trees, since we could
delete a cycle or replace a tree path by a chord. Give each tree its
own colour.

Suppose the bound fails. For arbitrarily large $K$ take a counterexample
of least order $N$ to $f(N)=K\sqrt N\log(2N)$. The forest bound implies
$N\to\infty$ as $K\to\infty$. Put $k=\lfloor f(N)\rfloor$.
By minimality and monotonicity of $f$ the graph is $k$-critical.

Let $s$ be as in Lemma~\ref{delete} with no designated vertex. Any
admissible set has label sum zero by handshaking. If $s>0$, we may
therefore colour the connected remainder and use one new colour for
the deleted set. It follows, also for $s=0$, that
\[
 \frac{Ks\log(2N)}{2\sqrt N}
 \le K(\sqrt N-\sqrt{N-s})\log(2N)
 \le f(N)-f(N-s)<1.
\]
Put $D=k/4$ and $H=\{v:d(v)\ge D\}$. By Lemma~\ref{low} with $A$ empty,
the other vertices are independent and labelled $1$. They have degree
at least two by 2-connectivity. Lemma~\ref{delete}(i) gives
$|C|=O(\sqrt N/K)<D$, so $H\subseteq C$.
Every tree of the forest meets $H$, since a tree outside $H$ would be
a singleton labelled $1$. Thus at most $|H|<k$ colours suffice, a contradiction.
\end{proof}

\section{The graph of forced pairs}\label{sec:pairs}

For the rest of the proof fix a sufficiently large $k$ satisfying
\eqref{gap} and a minimiser $(G,\ell)$ of order $n=m(k)\le T_k+1$.
Every feasible instance of order less than
$n$ admits $k$ colours, even if both graph and labels change.
Every feasible instance of order \emph{strictly less} than $n-k$
admits $k-1$ colours since $m(k-1)\ge n-k$ by~\eqref{gap}.

In particular, $G$ is $k$-critical, hence 2-connected. Also $s\le k$
with no designated vertex. Indeed, an admissible deletion of size
greater than $k$ leaving a connected graph would leave a feasible
instance on fewer than $n-k$ vertices. The deleted set could then
use the last colour.

Put $H=\{v:d(v)\ge k/4\}$, $h=|H|$ and $L=V(G)\setminus H$.
By Lemma~\ref{low}, $L$ is independent and every vertex in $L$ has
label $1$. Lemma~\ref{delete}(i) gives a set $C$ of size $O(k\log k)$
with $N(H\setminus C)\subseteq C$.

For $v\in C$ the set $X=N(v)\cap(H\setminus C)$ is independent and
$N(X)\subseteq C$. Since $G-v$ is connected, Lemma~\ref{delete}(ii)
gives $|X|\le 8k+|C|$. Counting edges from $H\setminus C$ to $C$ yields
$(h-|C|)k/4\le |C|(8k+|C|)$. Similarly, for $v\in H$, all neighbours
of $N(v)\cap L$ lie in $H$, so $|N(v)\cap L|\le8k+h$. We obtain
\begin{equation}\label{sparse}
 h=O(k\log^2 k),\qquad
 \sum_{y\in L}d(y)\le h(8k+h)=O(k^2\log^4 k).
\end{equation}

Let $J$ be the simple graph on $H$ whose edges are the pairs $N(y)$
for vertices $y\in L$ of degree two. We call all such $y$ witnesses
of their respective pairs. Since $k>8$, every degree-two vertex is
in $L$. A component of $J$ need not induce a connected subgraph of
$G$, but together with its witnesses it does.

In any colouring separating the ends of every edge of $J$, the
witnesses of a component can correct its parities once all vertices
outside the component and its witnesses are correct. Indeed, choose
one witness per edge of a spanning tree of the component and apply
Lemma~\ref{parity}. This also allows repeated witnesses of a pair.

\begin{lemma}\label{clique}
Every component of $J$ is complete.
\end{lemma}
\begin{proof}
Suppose $u,v$ lie in the same component $D$ of $J$ but $uv\notin E(J)$.
Replace $u,v$ in $G$ by a vertex $w$ of label $\ell(u)+\ell(v)$,
joining $w$ to each remaining vertex adjacent to exactly one of $u,v$.
No witness sees both $u$ and $v$, so every witness retains two distinct
neighbours.

If the new labelling is feasible, colour the smaller graph and give
$u,v$ the colour of $w$. A common neighbour gains either zero or two
same-colour neighbours. Every other vertex apart from $u,v$ retains its
same-colour degree. The witnesses still force distinct colours on
the ends of every edge of $J$. Correcting $D$ gives a contradiction.

Otherwise the total label sum is still zero, so some component $Q$ of
odd label sum avoids $w$. The image of $D$ and its witnesses is still
connected and contains $w$, hence avoids $Q$. In $G$ all attachments
of $Q$ are through $u,v$. Their neighbourhoods in $Q$ coincide, since
no vertex of $Q$ sees $w$, and are nonempty by connectivity of $G$.
If $Q$ were a singleton it would be labelled $1$ and witness the
missing pair $uv$.

We now colour two smaller graphs.
\begin{enumerate}
\item Replace $Q$ in $G$ by one vertex labelled $1$ adjacent precisely
to $u,v$. This preserves connectivity and the total label sum, and
forces $u,v$ to have different colours.
\item Take $G[V(Q)\cup\{u,v\}]$ with $u,v$ labelled $1,0$ respectively.
This graph is connected and feasible. It is smaller since it omits an internal
vertex of a $u,v$-path in $J$. If $u,v$ had the same colour
their same-colour degrees would be equal, even if $uv\in E(G)$.
\end{enumerate}
Permute the second colouring to agree with the first at $u,v$ and
discard the replacement vertex. Only $u,v$ can now have incorrect
parities. All witnesses of $D$ are in the first graph, so we can
correct $D$ as before.
\end{proof}

Let $a$ be the order of a largest component of $J$. Its vertices and
at least one witness for each pair account for $T_a$ vertices of $G$.
Thus $T_a\le n\le T_k+1$ and $a\le k$. The next section shows that
$a$ is close to $k$.

\section{Finding a large clique}\label{sec:large}

\begin{lemma}\label{near}
The largest component of $J$ has order $a\ge k-O(k^{3/4}\log^3 k)$.
\end{lemma}
\begin{proof}
Since $G$ needs more than $k$ colours, it suffices to colour it with
$a+O(k^{3/4}\log^3 k)$ colours. We partition $H$ into blocks so that
each large block can correct its own parities using vertices of $L$.
We reserve a few vertices in each large block to make these corrections
compatible.

To construct the partition of $H$,
put $t=\sqrt k$. Regard the neighbourhoods $N(y)$ for $y\in L$ with
$d(y)\le t$ as hyperedges on $H$, retaining multiplicities. Choose
a partition of $H$ maximising the number of blocks minus the number
of hyperedges meeting more than one block. Call the latter hyperedges
crossing. For a block $A$ put $L_A=\{y\in L:d(y)\le t,\ N(y)\subseteq A\}$.
We use two consequences of maximality.
\begin{itemize}
\item At most $b-1$ crossing hyperedges lie entirely in the union of
any $b$ blocks. Otherwise merging these blocks improves the objective.
In particular there are at most $h-1$ crossing hyperedges in total.
\item In any partition of a block $A$ into $r$ parts, at least $r-1$
hyperedges from $L_A$ meet more than one part. Otherwise refining $A$
improves the objective.
\end{itemize}

The second fact gives a tree on $A$ with distinct witnesses in $L_A$,
one per edge, each adjacent to both endpoints. This is the one-tree
case of the hypergraph partition theorem followed by reduction to a
tree~\cite{FKK,Lovasz}. We include a short proof by induction on $|A|$.
In contractions we keep multiplicities and discard singleton hyperedges.

The cases $|A|\le2$ are immediate. If a partition into $1<r<|A|$ parts
has exactly $r-1$ crossing hyperedges within $A$, the same lower bound
holds within each part and on contracting the parts. Indeed, splitting
one part into $s$ pieces must create at least $s-1$ further crossing
hyperedges, and a partition after contraction is a coarsening of the
original partition. Apply induction to the parts and to the contraction.
Lift each tree edge between parts by choosing one vertex in each part
from its witnessing hyperedge. These witnesses are separate from those
used within the parts.

If no such partition exists, reserve a hyperedge, choose a pair in
it, delete that hyperedge and identify the pair. A partition of the
smaller set into $r\ge2$ parts lifts to one with $r<|A|$ parts, so
originally at least $r$ hyperedges crossed it. At least $r-1$ remain.
Apply induction, lift the tree edges as above and join the split pair using the reserved
hyperedge.

We claim that $|L_A|\le\binom{|A|}{2}$. Otherwise delete $L_A$.
For each pair in $A$ add one vertex labelled $1$ with that pair as
its neighbourhood. Adjust one label on $A$ to keep the sum even. The new graph is
smaller and connected, since the new vertices connect all of $A$ and
the removed ones had no neighbours outside $A$. Its colouring gives
$A$ distinct colours. Remove the new vertices. All vertices outside
$A\cup L_A$ are correct, and distinct colours on $A$ ensure both
conditions of Lemma~\ref{parity} for the tree just found. We can thus
colour $L_A$ and correct $A$ for the original labels, a contradiction.

We next choose the vertices to reserve.
Call a block large if $|A|>t$. Let $b$ be the number of large blocks
and let $W$ consist of all vertices left after setting aside $A\cup L_A$
for each large block. Counting the small blocks, their internal
hyperedges, all crossing hyperedges and the vertices of $L$ of degree
greater than $t$, in this order, gives
\begin{equation}\label{small}
 |W|\le h+ht/2+(h-1)+t^{-1}\sum_{y\in L}d(y)
      =O(k^{3/2}\log^4 k)
\end{equation}
by~\eqref{sparse}. Here $\sum_{|A|\le t}\binom{|A|}{2}\le ht/2$.
If $b=0$, Corollary~\ref{coarse} gives $o(k)$ colours, a contradiction.
Thus $1\le b\le h/t$.

We will reserve a set $P$ of $O(\sqrt k\log^4 k)$ vertices from the large
blocks, meeting each of them, so that completing each $P_A=P\cap A$
to a clique makes $G[W\cup P]$ connected.

First meet each external neighbourhood of a component of $G[W]$.
These are nonempty by connectivity and lie in large blocks since
$N(L_A)\subseteq A$. By the sampling bound in Section~2,
$O((h/t)\log(2n))$ vertices meet all those of size at least $t$.

For each remaining component choose one external neighbour. A component
meeting $H$ has at least $k/4-t$ vertices, since each of its vertices
in $H$ has fewer than $t$ neighbours outside it. There are at most $|W|/(k/4-t)$ such
components. Every other one is a singleton $y\in L$ with $d(y)<t$.
Its neighbourhood meets at least two large blocks, since otherwise
$y$ would have been set aside. By the merging bound there are at most
$b-1$ such singletons.

Join two large blocks if there is an edge between them or if both
touch the same component of $G[W]$. This graph is connected by tracing paths in $G$, since $L_A$
only connects vertices within $A$. For each edge of a spanning tree
reserve the two block vertices realising it. If $b=1$, reserve any
vertex of the sole large block. This ensures connectivity even for
$W=\varnothing$ and adds at most $2(b-1)+1$ vertices. By~\eqref{sparse} and~\eqref{small},
\[
 |P|\le O\bigl((h/t)\log(2n)\bigr)+\frac{|W|}{k/4-t}+3b
       =O(\sqrt k\log^4 k).
\]

We now colour the unreserved vertices of the large blocks.
Give $P$ distinct temporary colours. Let $V_0$ be the remaining
vertices of the large blocks. Use a common palette of $a+q$ other
colours on $V_0$, where $q=\lceil k^{3/4}\rceil$. Independently for
each component $D$ of $J$, colour $V(D)\cap V_0$ by a uniform random
injection. This separates every internal degree-two pair. In any fixed
order of exposure each vertex has at least $q+1$ available colours,
so, given all previous choices, a specified colour has probability
at most $1/q$.

In each large block $A$, fix a tree with distinct witnesses in $L_A$ as above. We check both conditions
of Lemma~\ref{parity}.
\begin{itemize}
\item For each tree edge, require that the colour at either endpoint
differ from the colour at every other neighbour of its witness.
There are at most $2ht$ such comparisons, with at most $2ht/q$
expected failures.
\item For $y\in L_A$, we need a colour of odd multiplicity in $N(y)$.
Failure requires that $N(y)$ avoid $P$, have even size $4\le d\le t$
and admit a pairing into equal-coloured pairs. For a fixed pairing,
each later endpoint must receive the earlier endpoint's colour.
Successive conditioning and a union bound over the pairings give
probability at most
\[
 (d-1)!!\, q^{-d/2}\le (d/q)^{d/2}\le 16/q^2 .
\]
The middle expression decreases on $[4,t]$ for large $k$, since $t/q\to0$.
\end{itemize}
Fix an outcome with at most $2ht/q+16n/q^2=O(k^{3/4}\log^2 k)$
failures. Select one vertex from each failed comparison or failed
neighbourhood and give the selected vertices distinct fresh colours.
All selected vertices lie in $V_0$, since a temporary colour
occurs only once. No inequality previously satisfied
can fail, and every affected neighbourhood now contains a colour
occurring exactly once.

Each such neighbourhood lies in one block. Thus we may recolour $P$
arbitrarily provided each $P_A$ gets distinct colours unused on $V_0$.

It remains to ensure that the sum condition in Lemma~\ref{parity} holds
\emph{in each large block} $A$.
Let $m_A$ be the sum of the same-colour degrees at $A\cap V_0$ in $G[V_0]$,
including contributions from edges between blocks. Thus the sum of
$m_A$ over all large blocks is even, though $m_A$ itself may be odd.

Start with $G[W\cup P]$. For each pair in each $P_A$ add a vertex
labelled $1$ with that pair as its neighbourhood. The resulting graph
is connected by the choice of $P$. Keep the original labels on $W$ and, since
$P_A\ne\varnothing$, choose labels on each $P_A$ with sum
\begin{equation}\label{reserve}
 \ell(A)+|L_A|+m_A+\binom{|P_A|}{2}\pmod 2 .
\end{equation}
The last term cancels the labels of the added vertices. Thus the
total label sum is $\ell(W)+\sum_A(\ell(A)+|L_A|+m_A)=0$.
The order is at most $|W|+|P|+|P|^2=O(k^{3/2}\log^4 k)$.
Corollary~\ref{coarse} supplies a colouring with $O(k^{3/4}\log^3 k)$
colours disjoint from all colours on $V_0$.

The added vertices force distinct colours on $P_A$ and each contributes
exactly one to its same-colour degree sum. After their removal this sum
is $\ell(A)+|L_A|+m_A$ modulo two by~\eqref{reserve}. No same-colour
edge joins $W\cup P$ to $V_0$, so every vertex in $W$ remains correct,
including witnesses of crossing pairs. The demands on $A$ now sum to
\[
 \ell(A)-\bigl(\ell(A)+|L_A|+m_A\bigr)-m_A
 \equiv |L_A|\pmod 2 .
\]
By Lemma~\ref{parity}, we can colour each $L_A$ independently using no further
colours. Altogether we used at most $a+q+O(k^{3/4}\log^2 k)+O(k^{3/4}\log^3 k)$
colours, as required.
\end{proof}

\section{Eliminating the remainder}

Let $A$ be the vertex set of a largest component of $J$, and let $Y$
consist of \emph{all} degree-two witnesses of pairs in $A$. For
$R=V(G)\setminus(A\cup Y)$, Lemma~\ref{near} gives
\begin{equation}\label{remainder}
 |R|\le T_k+1-T_a
      =1+\tfrac12(k-a)(k+a+1)=O(k^{7/4}\log^3 k).
\end{equation}
We have $R\ne\varnothing$, since otherwise we could give $A$ distinct
colours and correct it using $Y$.

Suppose $a<k$. Deleting $i\in A$ and its witnesses removes at least
$a$ vertices. To use~\eqref{gap} it suffices to find more than $k-a$
further vertices in $R$ that we can delete and later give the same
new colour as $i$.

For each $i\in A$, form $G_i$ from $G[R]$ by adding a designated vertex
$r$ adjacent to the vertices with a neighbour in $A\setminus\{i\}$.
To see that $G_i$ is connected, start with the connected graph $G-i$.
Delete the witnesses of pairs containing $i$, which are now leaves.
The rest of $A\cup Y$ is connected by the witnesses of all remaining
pairs. Contracting it to $r$ and suppressing loops and repeated edges
gives $G_i$.

Give $r$ any label and give $x\in R$ the shifted label
$\ell_i(x)=\ell(x)+\mathbf1_{\{xi\in E(G)\}}$. Let $s_i$ be the
deletion parameter of Lemma~\ref{delete} in $G_i$ with $r$ required
to survive. We claim that
\begin{equation}\label{gain}
 s_i\le k-a\qquad\text{for every }i\in A.
\end{equation}

Otherwise let $S\subseteq R$ realise $s_i>k-a$. Delete from $G$ the
set $S$, the vertex $i$ and all witnesses of pairs containing $i$.
The remaining graph is connected, since it is obtained from $G_i-S$
by expanding $r$ back into a connected graph. Adjust one label on
$A\setminus\{i\}$ to make the total even. The remaining order is at most
\[
 n-|S|-1-(a-1)<n-k\le m(k-1),
\]
so $k-1$ colours suffice. The surviving witnesses force distinct
colours on $A\setminus\{i\}$.

Give $S\cup\{i\}$ a new colour. Every $x\in S$ now has same-colour
degree $d_S(x)+\mathbf1_{\{xi\in E(G)\}}\equiv\ell(x)$ by the shifted
labels. No vertex of $R\setminus S$ gains a same-colour neighbour.
Return to the original labels and recolour all of $Y$, including the
surviving witnesses, by applying Lemma~\ref{parity} to $A$. This gives a
$k$-colouring, proving~\eqref{gain}.

We next examine the degree structure of $G[R]$.
Put $B=\{x\in R:d_R(x)\ge k/4\}$ and $b=|B|$. By Lemma~\ref{low},
$R\setminus B$ is independent. There are no isolated vertices in
$G[R]$. Indeed, an isolate $x$ would have $d_A(x)\ge k>a$ if labelled
$0$, and no neighbours in $G$ if labelled $1$. Thus $b\ge1$.

If $d_R(x)=1$ and $\ell(x)=1$, then $d_A(x)\le1$ by Lemma~\ref{low},
with equality by 2-connectivity. Hence $x$ has degree two in $G$ and
lies in $L$. Its unique neighbour in $R$ lies in $H$ since $L$ is
independent. Thus $x$ witnesses an edge of $J$ leaving the component
$A$, a contradiction. Consequently every vertex of degree one in
$G[R]$ has label $0$ and $d_A(x)\ge k-1$ by Lemma~\ref{low}. Since
$a<k$, it sees all of $A$.

In particular every vertex of $R\setminus B$ has degree at least two
in each $G_i$. Apply Lemma~\ref{delete}(i) in $G_i$ with $H=B$ and
$D=k/4$. By Lemma~\ref{near}, \eqref{remainder} and~\eqref{gain},
the resulting set has size
\[
 O\bigl(k-a+(|R|+1)\log k/k\bigr)=O(k^{3/4}\log^4 k)=o(k).
\]
It must contain all of $B$, since any omitted vertex of $B$ would
have at least $k/4$ neighbours in it. Hence $b=o(k)$.

We now use the bound $b=o(k)$ to derive a contradiction.
Fix $z\in B$. We choose $i\in A$ so that $G_i-z$ remains connected.
Each component of $G[R]-z$ touches $A$ since $G-z$ is connected and
$R$ has no edges to $Y$. At most $b-1$ components meet
$B\setminus\{z\}$. Each rules out at most one choice of $i$, namely
its unique neighbour in $A$ if it has just one. Every other component
is a singleton of degree one in $G[R]$, hence sees all of $A$.
As $a>b$, we can choose $i$ so that all components still meet $r$.

In $G_i$, the set $X=N_G(z)\cap(R\setminus B)$ is independent, avoids
$r$, and has all its neighbours in $B\cup\{r\}$. Lemma~\ref{delete}(ii)
at $z$ now yields
\[
 k/4-b+1\le |X|\le 8s_i+b+1\le 8(k-a)+b+1=o(k),
\]
contradicting $b=o(k)$. This proves $a=k$.

It remains to determine the structure of the minimisers.
The vertices of $A$ and one witness per pair already account for $T_k$
vertices. Since $R\ne\varnothing$ and $n\le T_k+1$, we have $n=T_k+1$,
every pair has exactly one witness and $R=\{z\}$.

Give $A$ distinct colours. If $\ell(z)=1$, give $z$ the colour of any
neighbour in $A$, which exists by connectivity. If $\ell(z)=0$ and
$z$ misses a vertex of $A$, give it that vertex's colour. Either
choice satisfies $z$ and allows us to apply Lemma~\ref{parity} to $A$ and $Y$.
It follows that $\ell(z)=0$ and $N(z)=A$, as claimed.

This proves Theorem~\ref{threshold} at every sufficiently large index
satisfying~\eqref{gap}. The reduction in Section~1 completes the proof
of Theorem~\ref{threshold} and hence of Theorem~\ref{sharp}.
\hfill$\square$

\section*{Declaration on the use of AI}
The author used ChatGPT (OpenAI) to help check mathematical arguments,
identify relevant literature, and improve the exposition.
The author takes full responsibility for the content of this manuscript.

\end{document}